%% file: main.tex
\documentclass[11pt]{article}
\usepackage[utf8]{inputenc}
\usepackage[american]{babel}
\usepackage{lmodern}
\usepackage{comment}
\usepackage{amsthm,amssymb,amsmath}
\usepackage{mathtools}
\usepackage{graphicx,algorithmic,algorithm}%
\usepackage{enumerate, enumitem}

\usepackage{tikz,tikz-cd}
\usepackage{circuitikz}
\tikzcdset{scale cd/.style={every label/.append style={scale=#1},
    cells={nodes={scale=#1}}}}%
\usetikzlibrary{decorations.markings}
\usetikzlibrary{shapes}
\usepackage[letterpaper, margin=1in]{geometry}
\usepackage[colorlinks=true]{hyperref}
\usepackage[nameinlink,capitalize]{cleveref}
\usepackage{todonotes}
\usepackage{dsfont}
\usepackage[normalem]{ulem}
\definecolor{refgreen}{HTML}{006400}
\hypersetup{
    pdftitle={},
    pdfauthor={},
    linkcolor=refgreen
}
\hypersetup{
	pdftitle=   {},
	pdfauthor=  {}
}
\usepackage{authblk}
\usepackage{caption}
\usepackage{subcaption}
\usepackage{commath}

\newtheorem{theorem}{Theorem}[section]
\newtheorem{lemma}[theorem]{Lemma}

\newtheorem{conjecture}[theorem]{Conjecture}
\newtheorem{observation}[theorem]{Observation}
\crefname{observation}{Observation}{Observations}
\Crefname{observation}{Observation}{Observations}
\newtheorem{claim}[theorem]{Claim}
\crefname{claim}{Claim}{Claims}
\Crefname{claim}{Claim}{Claims}
\newtheorem{question}{Question}

\newenvironment{clproof}{\begin{list}{}{%
			\setlength{\leftmargin}{3mm}%
		} \item {\it Proof.} }{\hfill$\lozenge$\end{list}}

\newcommand\extrafootertext[1]{%
    \bgroup
    \renewcommand\thefootnote{\fnsymbol{footnote}}%
    \renewcommand\thempfootnote{\fnsymbol{mpfootnote}}%
    \footnotetext[0]{#1}%
    \egroup
}

\newcommand{\A}{\mathsf{A}}
\newcommand{\B}{\mathsf{B}}
\newcommand{\G}{\mathsf{G}}
\newcommand{\Leaf}{\mathsf{L}}

\renewcommand{\t}{\mathsf{t}}
\newcommand{\dagw}{\mathsf{dagw}}
\newcommand{\kw}{\mathsf{kw}}
\newcommand{\sreach}{\mathsf{SReach}^{\to}_\infty}
\newcommand{\scol}{\mathsf{scol}^\to_\infty}
\newcommand{\reaches}{\leadsto}

\title{Digraphs of bounded DAG-width and arbitrarily large Kelly-width}
\author[1]{Myounghwan Lee}
\author[1]{Hyemi Park}

\affil[1]{Department of Mathematics, Hanyang University, Seoul, South Korea.}
\date\today

\begin{document}

\maketitle

\extrafootertext{M.~Lee and H.~Park were supported by the National Research Foundation of Korea (NRF) grant funded by the Ministry of Science and ICT (No.~RS-2023-00211670).}

\extrafootertext{E-mail addresses: 
\texttt{sycuel@hanyang.ac.kr} (M.~Lee) and \texttt{gpal721@hanyang.ac.kr} (H.~Park)}

\begin{abstract}
DAG-width and Kelly-width are two directed analogs of tree-width.
In 2007, Hunter conjectured that each of these parameters is bounded by a constant multiple of the other.
Amiri, Kaiser, Kreutzer, Rabinovich, and Siebertz (STACS 2015) showed that the DAG-width of a digraph is bounded by a quadratic function of its Kelly-width.
We show that no function bounds Kelly-width in terms of DAG-width.
Specifically, for every integer $k\ge 6$, we construct a strongly connected digraph of DAG-width $5$ and Kelly-width $k$.
\end{abstract}

\section{Introduction}\label{sec:intro}
\emph{Tree-width} is a fundamental parameter in structural and algorithmic graph theory, defined in terms of tree-decompositions.
Graph classes of bounded tree-width can also be characterized in terms of balanced separators~\cite{RS1986GM2} or a cops and robber game~\cite{ST1993}.

Several directed analogs of tree-width have been introduced, including directed tree-width~\cite{JRST2001}, DAG-width~\cite{BDHKO2012}, and Kelly-width~\cite{HK2008}.
If $G$ is obtained from an undirected graph of tree-width $k$ by replacing each edge with a digon, then the directed tree-width of $G$ is $k$ and its DAG-width and Kelly-width are both $k+1$~\cite{BDHKO2012,HK2008,JRST2001}.
For general digraphs, bounded DAG-width implies bounded directed tree-width, and the same holds for bounded Kelly-width~\cite{BDHKO2012,HK2008}.
However, there is a class of digraphs of bounded directed tree-width on which both DAG-width and Kelly-width are unbounded~\cite{BDHKO2012,HK2008}.

DAG-width and Kelly-width can each be characterized by a graph searching game~\cite{BDHKO2012,HK2008}.
Motivated by a comparison of the graph searching games for DAG-width
and Kelly-width, Hunter~\cite[Conjecture 7.43]{H2007complexity} proposed the following conjecture.
\begin{conjecture}
There are constants $c_1$ and $c_2$ such that for every digraph $G$, we have 
\[\dagw(G)\le c_1\cdot\kw(G) \qquad\text{and}\qquad \kw(G)\le c_2\cdot\dagw(G).\]
\end{conjecture}

Amiri, Kaiser, Kreutzer, Rabinovich, and Siebertz~\cite[Theorem~4.4]{AKKRS2015} showed that the DAG-width of a digraph is bounded by a quadratic function of its Kelly-width.
In the other direction, it remained open whether the Kelly-width of a digraph is bounded by any function of its DAG-width~\cite[Section~4.3]{O2017}.
We answer this question in the negative by constructing strongly connected digraphs of DAG-width five and arbitrarily large Kelly-width.

\begin{theorem}\label{thm:main}
For all integers $h\ge 1$ and $m\ge h+4$, there is a strongly connected digraph $G_{h,m}$ such that $\dagw(G_{h,m})=5$ and $\kw(G_{h,m})=h+5$.
\end{theorem}

\paragraph*{Organization.}

For all positive integers $h$ and $m$, we construct $G_{h,m}$ using a complete $2m$-ary tree of height $h$, as described in~\cref{sec:construction}.
\Cref{fig:g21} illustrates the construction for $h=2$ and $m=1$.
In~\cref{sec:dagw}, we prove that $\dagw(G_{h,m})=5$.
In~\cref{sec:kw}, we prove that $\kw(G_{h,m})= h+5$ whenever $m\ge h+4$.
The result on DAG-width and the upper bound on Kelly-width hold for all positive integers $h$ and $m$.
We use the assumption $m\ge h+4$ only to prove the matching lower bound on Kelly-width.
We conclude with two open questions in~\cref{sec:concl}.

\section{Preliminaries}\label{sec:prelim}

For an integer $n$, let $[n]$ be the set of all positive integers at most $n$.

In this paper, all undirected graphs and digraphs are finite and simple.
For a digraph $G$, we denote by $V(G)$ and $E(G)$ the vertex set and the edge set of $G$, respectively.
For an edge $(u,v)$ of $G$, we say that $v$ is an \emph{out-neighbor} of $u$ and $u$ is an \emph{in-neighbor} of $v$.
For a vertex $v$ of $G$, let $N^+_G(v)$ denote the set of all out-neighbors of $v$ in $G$.
A vertex of $G$ with no in-neighbors is called a \emph{source}.
For a set $A$ of vertices in a digraph $G$, we denote by $G-A$ the digraph obtained from $G$ by removing all the vertices in $A$, and denote by $G[A]$ the subdigraph of $G$ induced by $A$.
For a vertex $v$ of a digraph $G$, we define $G-v\coloneqq G-\{v\}$.
A digraph is \emph{acyclic} if it has no directed cycle as a subdigraph.
For vertices $v,w$ of a digraph $G$, we write $v\reaches_G w$ if there is a directed path from $v$ to $w$ in $G$.
In this case, we say that $w$ is \emph{reachable} from $v$ in $G$.
We allow directed paths of length zero.
The \emph{internal vertices} of a directed path $P=v_0v_1\ldots v_k$ are the vertices $v_i$ with $0<i<k$.
A digraph $G$ is \emph{strongly connected} if $v\reaches_G w$ for all $v,w\in V(G)$.

A \emph{tree} is a connected undirected graph which has no cycle.
A \emph{rooted tree} is a pair $(T,r)$, where $T$ is a tree and $r$ is a node of $T$, called the root of $T$.
For a rooted tree $(T,r)$, a node $t\ne r$ of $T$ is a \emph{leaf} if it has degree one in $T$.
All other nodes are called \emph{internal nodes}.
A node $u$ of $T$ is a \emph{descendant} of a node $v$ if the unique path from $r$ to $u$ in $T$ contains $v$.
In this case, we say that $v$ is an \emph{ancestor} of $u$.
A descendant or an ancestor $u$ of $v$ is proper if $u\neq v$.
A node $u$ of $T$ is a \emph{child} of a node $v$ if it is a proper descendant of $v$ which is adjacent to $v$ in $T$.
In this case, we say that $v$ is the \emph{parent} of $u$.
The \emph{depth} of a node $u$ is the number of edges on the path from $r$ to $u$ in $T$.
For a node $u$ in $T$, let $T_u$ be the subtree of $T$ induced by the descendants of $u$.
The \emph{height} of a rooted tree $(T,r)$ is the maximum depth over all nodes in $T$.

\subsection{DAG-width, Kelly-width, and their other characterizations}

Let $G$ be a digraph and let $U,W$ be disjoint subsets of $V(G)$.
We say $W$ \emph{guards} $U$ in $G$ if every edge $(u,v) \in E(G)$ with $u\in U$ and $v\notin U$ satisfies that $v\in W$.
In this case, we call $W$ a \emph{guard} of $U$.
For a directed acyclic graph $D$, a family $\{Y_t:t\in V(D)\}$ of sets, and a node $s\in V(D)$, let $Y_s^\uparrow\coloneqq\bigcup_{s\reaches_D t}Y_t$.

\smallskip
\noindent
\textbf{DAG-width and the cop and robber game for DAG-width.}
A \emph{DAG-decomposition} of $G$ is a pair $(D, \mathcal{X})$ where $D$ is a directed acyclic graph and $\mathcal{X} = \{X_d\}_{d \in V(D)}$ is a family of subsets of $V(G)$, called bags, satisfying the following conditions.

\begin{enumerate}[label=$(\mathrm{D}\arabic*)$]
    \item $\bigcup_{d \in V(D)}X_d = V(G)$.
    \item If $d\reaches_D d'\reaches_D d''$, then $X_d\cap X_{d''}\subseteq X_{d'}$.
    \item For every edge $(d,d')\in E(D)$, the set $X_d\cap X_{d'}$ guards $X_{d'}^\uparrow\setminus X_d$.
    For every source $s$ of $D$, the empty set guards $X_s^\uparrow$.
\end{enumerate}

The \emph{width} of a DAG-decomposition is the maximum size of a bag. 
The \emph{DAG-width} $\dagw(G)$ of $G$ is the minimum width over all DAG-decompositions of $G$.

We use the following game characterization of DAG-width.
Let $G$ be a digraph and let $k$ be a nonnegative integer.
The cops first occupy a set of at most $k$ vertices, and the robber chooses an unoccupied vertex.
The cops know the position of the robber.
We assume that the cops occupy $X\subseteq V(G)$ and the robber is at $v$.
When the cops choose a new set $Y\subseteq V(G)$ of at most $k$ vertices, the robber may move to any vertex $w\notin Y$ reachable from $v$ in $G-(X\cap Y)$.
The robber may stay at $v$ if $v\notin Y$.
The cops \emph{win} if the robber has no legal position, either initially or after a move.

A strategy for the cops is \emph{robber-monotone} if, after each move from $(X,v)$ to $(Y,w)$ in a play following the strategy, every vertex reachable from $w$ in $G-Y$ is reachable from $v$ in $G-X$.
Berwanger, Dawar, Hunter, Kreutzer, and Obdr\v{z}\'alek showed the following formulation.

\begin{theorem}[Lemma~15 and Theorem~16 in \cite{BDHKO2012}]
For every digraph $G$, $\dagw(G)$ is the minimum number of cops that have a robber-monotone winning strategy on $G$.
\end{theorem}

\smallskip
\noindent
\textbf{Kelly-width and the strong $(\infty,\to)$-coloring number.}
A \emph{Kelly-decomposition} of a digraph $G$ is a triple $\mathcal{D} \coloneqq (D, \{B_t\}_{t \in V(D)}, \{W_t\}_{t \in V(D)})$, where $D$ is a directed acyclic graph, $B_t, W_t \subseteq V(G)$ for every $t \in V(D)$,
and the following conditions hold.

\begin{enumerate}[label=$(\mathrm{K}\arabic*)$]
    \item $\{B_t\}_{t \in V(D)}$ partitions $V(G)$.
    \item For every $t\in V(D)$, the set $W_t$ guards $B_t^\uparrow$.
    \item For every $s \in V(D)$, there is a linear ordering on its out-neighbors $t_1, \ldots,t_p$ so that for all $i \in [p]$, we have $W_{t_i}\subseteq B_s\cup W_s\cup\bigcup_{j<i}B_{t_j}^\uparrow$. 
    Similarly, there is a linear ordering $r_1, \ldots , r_q$ on the sources of $D$ such that $W_{r_i}\subseteq\bigcup_{j<i}B_{r_j}^\uparrow$. 
\end{enumerate}

The \emph{width} of a Kelly-decomposition is $\max \{\lvert B_t \cup W_t \rvert : t \in V(D) \}$.
The \emph{Kelly-width} $\kw(G)$ of $G$ is the minimum width over all Kelly-decompositions of $G$.

Meister, Telle, and Vatshelle~\cite[Lemma~3.3]{MTV2010} characterized digraphs of bounded Kelly-width in terms of vertex orderings.
To state this characterization, we use the terminology of Hatzel, Kwon, Lee, and Wiederrecht~\cite{HKLW2025}.
For a digraph $G$, let $\sigma=(v_n,\ldots, v_1)$ be a linear ordering of $V(G)$.
We notice that $v_i<_\sigma v_j$ if and only if $i>j$.
A vertex $v$ is \emph{strongly $(\infty,\to)$-reachable} from $w$ if $v\le_\sigma w$ and there is a directed path $P$ from $w$ to $v$ such that every internal vertex $u$ of $P$ satisfies $w\le_\sigma u$.
Let $\sreach[G,\sigma,v]$ be the set of all vertices which are strongly $(\infty,\to)$-reachable from $v$.
In particular, we notice that $v\in\sreach[G,\sigma,v]$ by the directed path of length zero.
The \emph{strong $(\infty,\to)$-coloring number} of $\sigma$ is the maximum size of $\sreach[G,\sigma,v]$ over all vertices $v$ of $G$.
The \emph{strong $(\infty,\to)$-coloring number} $\scol(G)$ of a digraph $G$ is the minimum strong $(\infty,\to)$-coloring number over all possible linear orderings of $V(G)$.
The characterization of Kelly-width by directed elimination orderings due to Hunter and Kreutzer~\cite[Lemma~2 and Theorem~9]{HK2008} gives the following theorem.
\begin{theorem}\label{thm:kwscol}
For a digraph $G$, we have $\kw(G)=\scol(G)$.
\end{theorem}

\subsection{The construction of $G_{h,m}$}\label{sec:construction}

Let $h$ and $m$ be positive integers.
Let $(T,r)$ be a rooted tree in which each internal node has $2m$ children and each leaf is at distance $h$ from $r$.
That is, $T$ is a complete $2m$-ary tree of height $h$.
For each internal node $u$, we label its children by $(\alpha, i)\in \{0,1\}\times [m]$.
Let $\mathsf{I}(T)$ and $\mathsf{L}(T)$ be the sets of internal nodes and leaves, respectively.

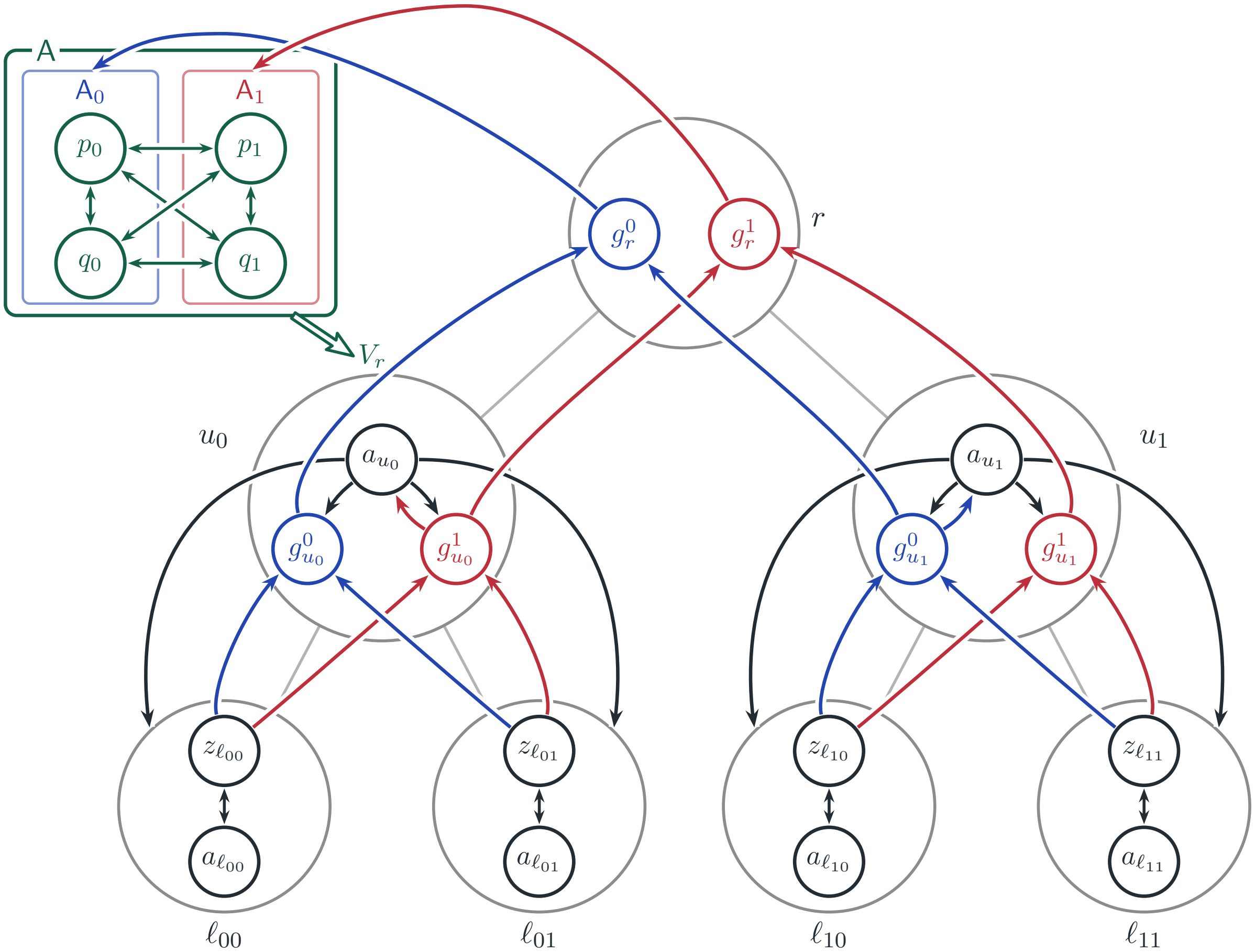
\begin{figure}[!t]
    \centering
    \input{figures/G21ex}
    \caption{The digraph $G_{2,1}$.
    Each large gray circle contains the vertices placed at one node of $T$.
    An arrow ending at $\A_\alpha$ or at a leaf circle represents an edge
    to each of the two vertices in that set.
    The green arrow from $\A$ to $V_r$ represents all edges
    $(p,v)$ with $p\in\A$ and $v\in V_r$.}
    \label{fig:g21}
\end{figure}

Let $G_\A$ be the digraph obtained from the complete graph on $\{p_0,q_0,p_1,q_1\}$ by replacing each edge with a digon.
For each $\alpha\in \{0,1\}$, we put $\A_{\alpha} \coloneqq \{p_{\alpha},q_{\alpha}\}$ and let $\A\coloneqq \A_0\cup \A_1$.
We construct the digraph $G_{h,m}$ from $G_\A$ by adding a set of vertices at each node of $T$.
\Cref{fig:g21} illustrates the construction for $h=2$ and $m=1$.

\smallskip
\noindent
\textbf{The vertices at each node.}
At each $u\in \mathsf{I}(T)$, we add $m$ \emph{gates} $g^{\alpha}_{u,1},\ldots, g^{\alpha}_{u,m}$ of each color $\alpha \in \{0,1\}$ and put $\mathsf{G}_{\alpha}(u)\coloneqq \{g^{\alpha}_{u,i}:i\in [m]\}$.
At each $\ell\in \mathsf{L}(T)$, we add $m$ \emph{leaf vertices} $z_{\ell,1},\ldots, z_{\ell,m}$ and put $\mathsf{L}_\ell\coloneqq \{z_{\ell,i}:i\in [m]\}$.
At every node $u$ with $u\neq r$, we add a vertex $a_u$, called its \emph{apex}.
All these vertices are new and pairwise distinct.
For each node $u$, let $V_u$ be the set of all vertices added at all nodes of $T_u$.
We notice that $V(G_{h,m})=\A\cup V_r$.

\smallskip
\noindent
\textbf{Attach the root to $G_\A$.}
We add an edge from each vertex of $\A$ to every vertex of $V_r$.
In the other direction, each gate $g^{\alpha}_{r,i}$ of color $\alpha \in \{0,1\}$ and index $i\in [m]$ at the root $r$ sends an edge to both vertices $p_{\alpha},q_{\alpha}$ of $\A_{\alpha}$.
Thus, $N^+_{G_{h,m}}(x)=V(G_{h,m})\setminus\{x\}$ for each $x\in \A$ and $N^+_{G_{h,m}}(g)=\A_\alpha$ for each $\alpha\in\{0,1\}$ and each $g\in\mathsf{G}_\alpha(r)$.

\smallskip
\noindent
\textbf{Attach a child to its parent.}
Let $u\in \mathsf{I}(T)$, and let $v$ be its child with index $(\alpha,i)$.
If $v$ is an internal node, then we have $N^+_{G_{h,m}}(g)=\mathsf{G}_\alpha(u)$ for each $g\in \mathsf{G}_\alpha(v)$, and $N^+_{G_{h,m}}(g)=\{g^{1-\alpha}_{u,i},a_v\}$ for each $g\in \mathsf{G}_{1-\alpha}(v)$.
If $v$ is a leaf, then for each $z\in \mathsf{L}_v$, we have
\[N^+_{G_{h,m}}(z)=\mathsf{G}_\alpha(u)\cup \{g^{1-\alpha}_{u,i},a_v\}.\]

\smallskip
\noindent
\textbf{The edges from each apex.}
For every node $u$ with $u\neq r$, we add an edge from $a_u$ to each vertex of $V_u\setminus\{a_u\}$.
These edges go to the other vertices placed at $u$ and every vertex placed at a proper descendant of $u$.
Thus, $N^+_{G_{h,m}}(a_u)=V_u\setminus \{a_u\}$.
This completes the construction of $G_{h,m}$.
The out-neighborhood of each vertex of $G_{h,m}$ is given in~\cref{tab:out-neighborhoods}.

\input{figures/out-nbrs}

\begin{observation}\label{obs:propGhm}
The following hold for $G_{h,m}$.
\begin{enumerate}[label=$(\arabic*)$]
    \item For every leaf vertex $z$ of $G_{h,m}$, every $\alpha\in \{0,1\}$, and every $p\in \A_\alpha$, there is a directed path from $z$ to $p$ whose internal vertices are all gates of color $\alpha$.
    \item The digraph $G_{h,m}$ is strongly connected.
\end{enumerate}
\end{observation}
\begin{proof}
Let $\alpha\in\{0,1\}$.
By~\cref{tab:out-neighborhoods}, every gate of color $\alpha$ at a non-root node $u$ of $T$ has an out-neighbor of color $\alpha$ at the parent of $u$.
Thus, every gate of color $\alpha$ can reach a root gate by a directed path consisting of gates of color $\alpha$.
Each root gate of color $\alpha$ sends an edge to both vertices of $\A_\alpha$.

For $(1)$, let $\ell$ be a leaf of $T$, let $z\in \Leaf_\ell$, and let $p\in \A_\alpha$.
The vertex $z$ has an out-neighbor of color $\alpha$ at the parent of $\ell$.
From this gate, we follow gates of color $\alpha$ to the root and then take the edge to $p$.

For $(2)$, every gate can reach a vertex of $\A$, and by $(1)$, the same holds for every leaf vertex of $G_{h,m}$.
Each apex $a_u$ sends an edge to a leaf vertex in $V_u$.
Thus, every vertex of $G_{h,m}$ outside $\A$ can reach a vertex of $\A$.
Since every vertex of $\A$ sends an edge to every other vertex of $G_{h,m}$, the digraph $G_{h,m}$ is strongly connected.
\end{proof}

Let $u$ be an internal node of $T$, and let $v$ be its child with index $(\alpha,i)$.
A vertex outside $V_v$ has an in-neighbor in $V_v$ if and only if it belongs to
\[\mathsf{G}_\alpha(u)\cup\{g^{1-\alpha}_{u,i}\}.\]

\section{DAG-width of $G_{h,m}$}\label{sec:dagw}

In this section, we show that $\dagw(G_{h,m})= 5$ for all positive integers $h$ and $m$.
We write $G=G_{h,m}$.
We use the visible cops and robber game from~\cref{sec:prelim}.
Starting at the root and proceeding toward the leaves, we recursively define a two-element set $\B_\alpha(u)\subseteq V(G)$ for each node $u$ of $T$ and each $\alpha\in\{0,1\}$.
For each $\alpha\in \{0,1\}$, let $\B_\alpha(r)\coloneqq \A_\alpha$.
If $w$ is a child of $u$ with index $(\alpha,i)$, let
\[\B_\alpha(w)\coloneqq \B_\alpha(u)\qquad\text{and}\qquad \B_{1-\alpha}(w)\coloneqq \{g^{1-\alpha}_{u,i},a_w\}.\]
Let $\B(u)\coloneqq \B_0(u)\cup \B_1(u)$ for each $u\in V(T)$.
By the construction, one can observe that $\B_0(u)$ and $\B_1(u)$ are disjoint for each $u\in V(T)$.

While the cops keep $\B(u)$ occupied, a robber at a gate of $u$ can leave that gate only by following gates of the same color toward the root.
More precisely, the next lemma describes all vertices reachable from a gate of color $\alpha$ at $u$ when the cops occupy only the two vertices of $\B_\alpha(u)$.

\begin{lemma}\label{lem:reachable}
Let $u$ be an internal node of $T$, let $\alpha\in\{0,1\}$, and let $g\in\mathsf{G}_\alpha(u)$.
\begin{enumerate}[label=$(\arabic*)$]
    \item In the digraph $G[V_u\setminus \mathsf{B}_\alpha(u)]$, the vertex $g$ is the only vertex which is reachable from~$g$.
    \item Let $u=u_1,\ldots,u_k=r$ be the unique path from $u$ to $r$ in $T$.
    Let $k'$ be the largest integer in $[k]$ such that, for every $j$ with $1\le j<k'$, the first coordinate of the index of $u_j$ at $u_{j+1}$ is $\alpha$.
    Then the set of vertices reachable from $g$ in $G-\B_\alpha(u)$ is
    \[\{g\}\cup\bigcup_{2\le j\le k'}\mathsf{G}_\alpha(u_j).\]
    Moreover, each edge on a directed path from $g$ in $G-\B_\alpha(u)$ goes from a gate in $\mathsf{G}_\alpha(u_j)$ to a gate in $\mathsf{G}_\alpha(u_{j+1})$ for some $j$ with $1\le j<k'$.
\end{enumerate}
\end{lemma}
\begin{proof}
The set $\B_\alpha(r)=\A_\alpha$ contains no gate.
For two nodes $v,w$ of $T$, if $w$ is a child of $v$, then either $\B_\alpha(w)=\B_\alpha(v)$ or $\B_\alpha(w)$ consists of $a_w$ and a gate of color $\alpha$ at $v$.
Thus, for each node $t$ of $T$, every gate in $\B_\alpha(t)$ has color $\alpha$ and lies at a proper ancestor of $t$.
In particular, $g\notin\B_\alpha(u)$.

For $(1)$, if $u=r$, then $N^+_G(g)=\A_\alpha=\B_\alpha(r)$.
This implies $\{x\in V(G):g\reaches_{G[V_r\setminus \mathsf{B}_\alpha(r)]}x\}=\{g\}$.
So, we may assume that $u\neq r$.
Let $u'$ be the parent of $u$ and let $(\beta,i)$ be the index of $u$ at $u'$ in $T$.
By~\cref{tab:out-neighborhoods}, if $\beta=\alpha$, then $N^+_G(g)=\mathsf{G}_\alpha(u')$.
All these gates lie at $u'$ and so outside $V_u$.
If $\beta=1-\alpha$, then $N^+_G(g)=\{g^\alpha_{u',i},a_u\}$.
Thus, $g$ has no out-neighbor in $V_u\setminus\B_\alpha(u)$.
This proves $(1)$.

For $(2)$, we follow the path from $u=u_1$ toward the root $r$ in $T$.
By the choice of $k'$, for each $j$ with $1\le j<k'$, the first coordinate of the index of $u_j$ at $u_{j+1}$ is $\alpha$.
Thus, $\B_\alpha(u_j)=\B_{\alpha}(u_{j+1})$ for each $1\le j<k'$.
That is, $\B_\alpha(u_j)=\B_\alpha(u)$ for every $1\le j\le k'$.
Since $\B_\alpha(u_j)$ contains no gate at $u_j$, all gates of color $\alpha$ at these nodes remain in $G-\B_\alpha(u)$.

By~\cref{tab:out-neighborhoods}, for each $j$ with $1\le j<k'$, the out-neighbors of every gate in $\mathsf{G}_\alpha(u_j)$ are precisely the gates in $\mathsf{G}_\alpha(u_{j+1})$.
Thus, starting at $g$, we can reach every gate in $\mathsf{G}_\alpha(u_j)$ for each $j$ with $2\le j\le k'$.

It remains to show that no gate in $\mathsf{G}_\alpha(u_{k'})$ has an out-neighbor in $G-\B_{\alpha}(u)$.
Let $x\in \mathsf{G}_\alpha(u_{k'})$.
If $u_{k'}=r$, then by~\cref{tab:out-neighborhoods}, we have
\[N^+_G(x)=\A_\alpha=\B_{\alpha}(u_{k'})=\B_{\alpha}(u).\]
So, we may assume that $u_{k'}\neq r$.
By the maximality of $k'$, the index of $u_{k'}$ at its parent $u_{k'+1}$ is $(1-\alpha,j')$ for some $j'\in [m]$.
By~\cref{tab:out-neighborhoods} and the definition of $\B_\alpha$, we have
\[N^+_G(x)=\big\{g^{\alpha}_{u_{k'+1},j'},a_{u_{k'}}\big\}=\B_\alpha(u_{k'})=\B_\alpha(u).\]
Thus, $x$ has no out-neighbor in $G-\B_\alpha(u)$ in either case.
This proves $(2)$.
\end{proof}

The next two lemmas show that $\dagw(G_{h,m}) = 5$.
We first prove the upper bound and then the lower bound.

\begin{lemma}\label{lem:mainDAGw_Ubound}
For all positive integers $h$ and $m$, we have $\dagw(G_{h,m})\le 5$.
\end{lemma}
\begin{proof}
We give a robber-monotone winning strategy for five cops.
The cops first occupy $\A = \B(r)$, so the robber chooses a vertex in $V_r$.
More generally, suppose that the cops occupy $\B(u)$ and that the robber is at a vertex $x\in V_u\setminus \B(u)$.
We show that the cops can capture the robber or reach the same situation at a child of $u$.

Suppose that the cops occupy $X$ and the robber is at a vertex $v\notin X$.
The cops choose $Y$ as their next set of occupied vertices.
During the move, the vertices of $X\cap Y$ remain occupied.
In response, the robber may move from $v$ to any vertex $w\notin Y$ reachable from $v$ in $G-(X\cap Y)$.
We say that the cops' move is \emph{robber-monotone} if for every such $w$, every vertex reachable from $w$ in $G-Y$ is reachable from $v$ in $G-X$.
By the definition of the robber-monotone strategy, a strategy for the cops is robber-monotone if and only if every move the cops make in every play following the strategy is robber-monotone.

The move is robber-monotone if and only if no vertex of $X\setminus Y$ is reachable from $v$ in $G-(X\cap Y)$.
Indeed, if some $p\in X\setminus Y$ is reachable, the robber may end the move at $p$.
Then the vertex $p$ is reachable from itself in $G-Y$, although $p$ was unreachable from $v$ in $G-X$.
Conversely, suppose that no such $p$ is reachable.
Let $z$ be reachable from $w$ in $G-Y$ after a legal response from $v$ to $w$ of the robber.
Then $z$ is reachable from $v$ in $G-(X\cap Y)$.
Every directed path from $v$ in $G-(X\cap Y)$ avoids $X\setminus Y$.
Hence $z$ is reachable from $v$ in $G-X$.

We will use the following consequence of~\cref{lem:reachable}(2).
Let $g$ be a gate of color $\gamma\in \{0,1\}$ at a node $t$ of $T$, and let $y$ be a vertex reachable from $g$ in $G-\B_\gamma(t)$.
By~\cref{lem:reachable}(2), $y$ is a gate of color $\gamma$ at an ancestor $s$ of $t$ in $T$.
If $y=g$, then $s=t$.
If $y\neq g$, then $s$ is a proper ancestor of $t$.
For each edge on the path from $t$ to $s$ in $T$, the first coordinate of the child's index at its parent is $\gamma$.
By the recursive definition of $\B_\gamma$, we have $\B_\gamma(s)=\B_\gamma(t)$ in both cases.

\begin{claim}\label{cl:upwardchase}
Let $t$ be an internal node of $T$, let $\gamma\in \{0,1\}$, and let $S\subseteq V(G)$ be a set of at most four vertices with $\B_\gamma(t)\subseteq S$.
Assume that the set $S^*$ of vertices occupied by the cops satisfies $S\subseteq S^*$ and $\abs{S^*\setminus S}\le 1$, and that the robber is at a gate $y\in \G_\gamma(t)\setminus S^*$.
If no vertex of $S^*\setminus S$ is reachable from $y$ in $G-S$, then at most five cops can capture the robber by a robber-monotone strategy which keeps every vertex of $S$ occupied.
\end{claim}
\begin{clproof}
Since $\abs{S}\le 4$ and $y\notin S$, we have $\abs{S\cup\{y\}}\le 5$.
The cops move from $S^*$ to $S\cup\{y\}$.
The vertices of $S$ remain occupied, and $S^*\setminus S$ is precisely the set of vertices the cops leave.
By assumption, none of these vertices is reachable from $y$ in $G-S$.
Thus the move is robber-monotone.

If the robber escapes, then the robber must leave $y$.
Since $\B_\gamma(t)\subseteq S$, the robber ends the move at a gate $y'$ of color $\gamma$ at a proper ancestor $s$ of $t$, with $\B_\gamma(s)=\B_\gamma(t)\subseteq S$.
By~\cref{lem:reachable}(2) at $y'$, every vertex other than $y'$ reachable from $y'$ in $G-S$ is a gate at a proper ancestor of $s$.
In particular, $y$ is not reachable from $y'$ in $G-S$.

The cops now occupy $S\cup\{y\}$, and the robber is at $y'$.
The four cops keep $S$ occupied and the fifth cop moves from $y$ to $y'$.
The only vertex the cops leave is $y$, so this move is robber-monotone.
After each subsequent escape, the same argument allows the cop to move to the robber's new gate, while the other four cops keep $S$ occupied.

Let $d$ be the depth of $t$.
Each time the robber escapes, the depth of the node containing the robber's gate strictly decreases.
Therefore the robber can escape at most $d$ times, and the cops capture the robber within $d+1$ moves.
This proves the claim.
\end{clproof}

With the cops on $\B(u)$, we now describe their strategy in three cases according to the position of $x$ in $V_u$.
In the first two cases, the cops capture the robber.
In the third case, the cops either capture the robber, or continue the strategy at a child of $u$.

\smallskip
\noindent
\textbf{Case 1. $x$ is a gate of color $\alpha$ at $u$.}
We apply~\cref{cl:upwardchase} with $S=S^*=\B(u)$, which contains $\B_\alpha(u)$.

\smallskip
\noindent
\textbf{Case 2. $x$ is a leaf vertex at $u$.}
Let $v$ be the parent of $u$, and let $(\alpha,i)$ be the index of $u$ at $v$.
The four cops on $\B(u)$ stay in place while the fifth cop moves to $x$, so the move is robber-monotone.
Suppose that the robber escapes to a vertex $y$.
Let $P$ be a directed path from $x$ to $y$ in $G-\B(u)$.
Since the fifth cop occupies $x$ at the end of the cops' move, we have $y\neq x$.
Let $g$ be the vertex immediately after $x$ on $P$.
By~\cref{tab:out-neighborhoods}, every out-neighbor of $x$ outside $\G_\alpha(v)$ belongs to $\{g_{v,i}^{1-\alpha},a_u\}=\B_{1-\alpha}(u)\subseteq \B(u)$.
Since $P$ avoids $\B(u)$, we have $g\in \G_\alpha(v)$.

The subpath of $P$ from $g$ to $y$ avoids $\B_\alpha(v)=\B_\alpha(u)$.
By~\cref{lem:reachable}(2), $y$ is a gate of color $\alpha$ at a node $t$ with $\B_\alpha(t)=\B_\alpha(u)$, including the case that $y=g$ and $t=v$.
Since $\B_{\alpha}(u)\subseteq \B(u)$, every vertex reachable from $y$ in $G-\B(u)$ is a gate by~\cref{lem:reachable}(2).
In particular, the leaf vertex $x$ is not reachable from $y$ in $G-\B(u)$.
We apply~\cref{cl:upwardchase} with $S=\B(u)$ and $S^*=S\cup\{x\}$.

\smallskip
\noindent
\textbf{Case 3. $x$ belongs to $V_w$ for a child $w$ of $u$.}
Let $(\alpha,i)$ be the index of $w$ at $u$.
We put $\beta\coloneqq 1-\alpha$ and $g\coloneqq g^\beta_{u,i}$.
Every edge leaving $V_w$ ends in $\G_\alpha(u)\cup \{g\}$.

\input{figures/clcase3}

\begin{claim}\label{cl:case3}
Assume that the cops occupy exactly the four vertices of $\B(u)$ and that the robber is at a vertex $x\in V_w$.
Then the five cops have a robber-monotone strategy to capture the robber or reach a position in which the cops occupy $\B(w)$ and the robber is at a vertex in $V_w\setminus \B(w)$.
\end{claim}
\begin{clproof}
\Cref{fig:case3} illustrates the two moves for $m=1$ when the robber stays at $x$ during both moves.
The four cops on $\B(u)$ stay in place, and the fifth cop moves to the gate $g=g^\beta_{u,i}$ at $u$.
Since the cops keep every vertex of $\B(u)$ occupied, the first move is robber-monotone.
Let $z$ be the robber's position after the first move.
Then $z\notin \B(u)\cup\{g\}$ and there is a directed path $P$ from $x$ to $z$ in $G-\B(u)$.

We first assume that $z\notin V_w$.
Let $y$ be the first vertex of $P$ outside $V_w$.
Since $x\in V_w$, the edge of $P$ entering $y$ leaves $V_w$.
Hence we have $y\in \G_\alpha(u)\cup \{g\}$.
Let $\gamma$ be the color of $y$.
The subpath of $P$ from $y$ to $z$ avoids $\B_\gamma(u)$.
By~\cref{lem:reachable}(2) and the recursive definition of $\B_\gamma$, the vertex $z$ is a gate of color $\gamma$ at an ancestor $t$ of $u$, and $\B_\gamma(t)=\B_\gamma(u)$.

We show that $g$ is not reachable from $z$ in $G-\B(u)$.
If $y\in \G_\alpha(u)$, then $\gamma=\alpha$.
Since $\B_\alpha(t)=\B_\alpha(u)\subseteq \B(u)$, every vertex reachable from $z$ in $G-\B(u)$ is a gate of color $\alpha$ by~\cref{lem:reachable}(2), while $g$ has color $\beta$.
If $y=g$, then $\gamma=\beta$ and $z\neq g$, since the fifth cop occupies $g$ at the end of the move.
By~\cref{lem:reachable}(2) at $g$, the node $t$ is a proper ancestor of $u$.
By~\cref{lem:reachable}(2) at $z$, every vertex other than $z$ reachable from $z$ in $G-\B(u)$ is a gate at a proper ancestor of $t$.
The gate $g$ lies at $u$, so the robber cannot reach $g$ from $z$.
In both cases, we apply~\cref{cl:upwardchase} with $S=\B(u)$ and $S^*=S\cup\{g\}$ to capture the robber.

Now, we assume that $z\in V_w$.
For the second move, the cops keep $\B_\alpha(u)\cup \{g\}$ occupied and place a cop on $a_w$.
The new occupied set is $\B_\alpha(u)\cup \{g,a_w\}=\B(w)$, and the cops leave precisely the vertices of $\B_\beta(u)$.
We show that no vertex of $\B_\beta(u)$ is reachable from $z$ in $G-(\B_\alpha(u)\cup \{g\})$.

By the recursive definition of $\B_\beta(u)$, each of its vertices belongs to $\A$ or is placed at a node on the path from $r$ to $u$ in $T$.
Thus both vertices of $\B_\beta(u)$ lie outside $V_w$.
Let $Q$ be a directed path from $z$ in $G-(\B_\alpha(u)\cup \{g\})$ which leaves $V_w$, and let $q$ be the first vertex of $Q$ outside $V_w$.
Every edge leaving $V_w$ ends in $\G_\alpha(u)\cup \{g\}$.
Since $Q$ avoids $g$, we have $q\in \G_\alpha(u)$.
Since $Q$ avoids $\B_\alpha(u)$, every vertex of $Q$ from $q$ onward is a gate of color $\alpha$ by~\cref{lem:reachable}(2).
The set $\B_\beta(u)$ contains no gate of color $\alpha$.
Thus $Q$ avoids $\B_\beta(u)$.
This implies that no vertex of $\B_\beta(u)$ is reachable from $z$ in $G-(\B_\alpha(u)\cup \{g\})$.
That is, the second move is robber-monotone.

If the robber has no legal response to the second move, the cops capture the robber.
Otherwise, let $z'$ be the robber's position after the second move, so $z'\notin \B(w)$.
The cops and the robber move as follows.
\[\bigl(\B(u),x\bigr)\xrightarrow{\,G-\B(u)\,}\bigl(\B(u)\cup\{g\},z\bigr)\xrightarrow{\,G-(\B_\alpha(u)\cup\{g\})\,}\bigl(\B(w),z'\bigr).\]
If $z'\in V_w$, then the cops occupy $\B(w)$ and the robber is at a vertex of $V_w\setminus \B(w)$, as desired.

Suppose that $z'\notin V_w$.
Let $P'$ be a directed path from $z$ to $z'$ in $G-(\B_\alpha(u)\cup \{g\})$.
The first vertex of $P'$ outside $V_w$ is a gate in $\G_\alpha(u)$.
By~\cref{lem:reachable}(2), $z'$ is a gate of color $\alpha$ at a node $t$ with
\[\B_\alpha(t)=\B_\alpha(u)=\B_\alpha(w)\subseteq \B(w).\]
The cops now occupy exactly $\B(w)$, so we apply~\cref{cl:upwardchase} with $S=S^*=\B(w)$ to capture the robber.
\end{clproof}

The three cases cover every vertex $x\in V_u\setminus\B(u)$.
Indeed, if $u\neq r$, then $a_u\in \B(u)$, so the robber cannot be at $a_u$.
Whenever the cops continue the strategy at a child of $u$, the depth of the current node increases by one.
Starting at the root, the cops can continue at a child at most $h$ times.
At a leaf, every unoccupied vertex in its subtree is a leaf vertex, so Case 2 applies.
Thus the five cops capture the robber by a robber-monotone strategy.
This implies that $\dagw(G_{h,m})\le 5$.
\end{proof}

\begin{lemma}\label{lem:mainDAGw_Lbound}
For all positive integers $h$ and $m$, we have $\dagw(G_{h,m}) \ge 5$.
\end{lemma}
\begin{proof}
We give a strategy for the robber against four cops.
Let $\ell$ be a leaf of $T$, and let $z\in \Leaf_\ell$.
Each vertex of $\A$ has an edge to $z$, and $\A$ induces a bidirected clique on four vertices.
For each $q\in\A$, \cref{obs:propGhm}(1) gives a directed path from $z$ to $q$ whose internal vertices are gates and so lie outside $\A$.

After each placement of a cop set $X$, the robber will be at $z$ if $X=\A$ and at a vertex of $\A\setminus X$ otherwise.
We assume that the robber is in the specified position and that the cops move from $X$ to $Y$.

\smallskip
\noindent
\textbf{Case 1. $Y=\A$.}
If $X=\A$, then the robber is at $z$ and stays at $z$.
If $X\neq \A$, then the robber is at a vertex $p\in\A\setminus X$ and follows the edge $(p,z)$.
Since $p\notin X$ and $z\notin Y$, the edge $(p,z)$ avoids $X\cap Y$.
In both cases, the robber ends the move at $z\notin Y$.

\smallskip
\noindent
\textbf{Case 2. $Y\neq \A$.}
Since $\abs{Y}\le 4$, the robber can choose a vertex $q\in \A\setminus Y$.
If $X\neq \A$, then the robber is at a vertex $p\in \A\setminus X$.
The robber stays at $p$ if $p=q$ and follows the edge $(p,q)$, otherwise.
Since $p\notin X$ and $q\notin Y$, both responses avoid $X\cap Y$.

If $X=\A$, then the robber is at $z$.
The robber follows a directed path from $z$ to $q$ given by~\cref{obs:propGhm}(1).
The starting vertex $z$ and every internal vertex of the directed path lie outside $X=\A$, and $q\notin Y$.
Hence the directed path avoids $X\cap Y$.
In both cases, the robber ends the move at $q\in \A\setminus Y$.

The robber has a legal response to every move of the four cops.
So, four cops cannot capture the robber.
This implies that $\dagw(G_{h,m})>4$.
\end{proof}

\section{Kelly-width of $G_{h,m}$}\label{sec:kw}

In this section, we show that $\kw(G_{h,m})= h+5$ whenever $h\ge 1$ and $m\ge h+4$.
We write $G=G_{h,m}$.
By~\cref{thm:kwscol}, we have $\kw(G)=\scol(G)$.

Given a linear ordering $\sigma=(v_n,\ldots, v_1)$ of $V(G)$, we delete the vertices in the ordering $v_1,\ldots, v_n$.
We say that a vertex is \emph{live} until it is eliminated.
Immediately before $v_i$ is eliminated, a live vertex $v\neq v_i$ belongs to $\sreach[G,\sigma,v_i]$ if and only if there is a directed path from $v_i$ to $v$ whose internal vertices have already been eliminated.

\begin{lemma}\label{lem:mainKw_Ubound}
For all positive integers $h$ and $m$, we have $\kw(G_{h,m})\le h+5$.
\end{lemma}
\begin{proof}
Let $\sigma$ be a linear ordering of $V(G)$ whose reverse is the following elimination order:
\begin{enumerate}[label=$(\arabic*)$]
    \item Eliminate all gates in order of increasing depth of their nodes in $T$.
    \item Eliminate all leaf vertices.
    \item Eliminate all apices in order of decreasing depth of their nodes in $T$.
    \item Eliminate all vertices of $\A$.
\end{enumerate}
In $(1)$ and $(3)$, vertices at the same depth can be eliminated in an arbitrary order.
In $(2)$ and $(4)$, the order within each step is arbitrary.

Let $x\in V(G)$.
We show that $\lvert\sreach[G,\sigma,x]\rvert\le h+5$.
Let $y\in \sreach[G,\sigma,x]\setminus\{x\}$.
Then $y<_\sigma x$.
We choose a directed path $P$ from $x$ to $y$ such that $x<_\sigma w$ for every internal vertex $w$ of $P$.
Thus, immediately before $x$ is eliminated, the vertex $y$ is live and every internal vertex of $P$ has already been eliminated.

\noindent
\textbf{Case 1. $x$ is a gate of color $\alpha$ at a node $u$.}
Let $d$ be the number of edges on the unique path from $r$ to $u$ in $T$.
Since $u$ is an internal node, we have $d\le h-1$.
Every internal vertex of $P$ is a gate, since only gates are eliminated in $(1)$.
By~\cref{tab:out-neighborhoods}, if $(g_1,g_2)$ is an edge of $G$ from a gate at a node $v$ to a gate at a node $w$, then $w$ is the parent of $v$ in $T$, and both $g_1$ and $g_2$ have the same color.
Since $x\in \mathsf{G}_\alpha(u)$, every gate on $P$ after $x$ has color $\alpha$ and lies at a proper ancestor of $u$.
All gates at proper ancestors of $u$ were eliminated before $x$.
Since $y$ is live, $y$ cannot be a gate.
Let $g$ be the gate immediately preceding $y$ on $P$.
If $g$ is at a non-root node $w$, then $y=a_w$.
If $g$ is at $r$, then $y\in \A_\alpha$.
The path from $u$ to $r$ contains $d$ non-root nodes, and $\abs{\A_\alpha}=2$.
Hence there are at most $d+2$ possible choices for $y$.
Including $x$ itself, we have
\[\abs{\sreach[G,\sigma,x]}\le 1+(d+2)\le h+2.\]

\noindent
\textbf{Case 2. $x$ is a leaf vertex in $\Leaf_\ell$.}
When $x$ is eliminated, all gates have been eliminated, and all apices and vertices of $\A$ are still live.
If the first edge of $P$ is $(x,a_\ell)$, then $y=a_\ell$, since $a_\ell$ cannot be an internal vertex of $P$.
Otherwise, $P$ first reaches a gate at the parent of $\ell$ by~\cref{tab:out-neighborhoods}.
By the description of edges between gates in Case 1, every gate on $P$ lies at a proper ancestor of $\ell$.
Thus, $P$ ends either at an apex on the path from $\ell$ to $r$ in $T$ or at a vertex of $\A$.
The path from $\ell$ to $r$ in $T$ contains $h$ non-root nodes.
Including $x$ itself, we have
\[\abs{\sreach[G,\sigma,x]}\le 1+h+4=h+5.\]

\noindent
\textbf{Case 3. $x$ is an apex.}
Let $u$ be the non-root node of $T$ with $x=a_u$, and let $d$ be the number of edges on the unique path from $r$ to $u$ in $T$.
Since $u$ is a non-root node and $T$ has height $h$, we have $d\in [h]$.
All gates and leaf vertices were eliminated in $(1)$ and $(2)$, respectively.
Every apex at a proper descendant of $u$ was eliminated before $x$ in $(3)$.
Thus, every vertex of $V_u\setminus \{x\}$ was eliminated before $x$.
Since $y$ is live and $y\neq x$, we have $y\notin V_u$.

Let $g$ be the first vertex of $P$ outside $V_u$.
By the construction, $g$ is a gate at the parent of $u$.
Since $y$ is live and every gate was eliminated before $x$, the vertex $y$ is not a gate.
Let $z$ be the first vertex outside the set of gates on the subpath of $P$ from $g$ to $y$.
By the description of edges between gates in Case~1, the gate immediately preceding $z$ lies at a proper ancestor of $u$.
By~\cref{tab:out-neighborhoods}, either $z=a_w$ for a non-root proper ancestor $w$ of $u$, or $z\in \A$.
All apices at proper ancestors of $u$ and all vertices of $\A$ are still live.
Hence we have $z=y$, since every internal vertex of $P$ was eliminated before $x$.

The path from $u$ to $r$ contains $d-1$ nodes other than $u$ and $r$.
Hence there are at most $(d-1)+4$ possible choices for $y$.
Including $x$ itself, we have
\[\abs{\sreach[G,\sigma,x]}\le 1+(d-1)+4=d+4\le h+4.\]

\noindent
\textbf{Case 4. $x$ belongs to $\A$.}
Only vertices of $\A$ are still live.
So, we have $\abs{\sreach[G,\sigma,x]}\le 4$.

Therefore, we have $\scol(G)\le h+5$.
By~\cref{thm:kwscol}, we have $\kw(G)\le h+5$.
\end{proof}

The following lemma implies that $\scol(G_{h,m})\ge h+5$ when $h\ge 1$ and $m\ge h+4$.
\begin{lemma}\label{lem:mainKw_Lbound}
Let $h\ge 1$ and $m\ge h+4$ be integers.
For every ordering $\sigma$ of $V(G_{h,m})$, there is a vertex $z$ such that $\big\lvert\sreach[G_{h,m},\sigma,z]\big\rvert\ge h+5$.
\end{lemma}
\begin{proof}
Let $\sigma=(v_n,\ldots,v_1)$ be a linear ordering of $V(G)$.
For each vertex $x\in V(G)$, let $\t(x)$ denote the step at which $x$ is eliminated.
Since the vertices are eliminated in the order $v_1,\ldots,v_n$, we have $\t(v_i)=i$ for each $i\in[n]$.

Suppose that some vertex $x$ has a set $W$ of $m$ out-neighbors which are still live immediately before $x$ is eliminated.
For every $y\in W$, the edge $(x,y)$ gives $y\in \sreach[G,\sigma,x]$.
Including $x$ itself, we have $\abs{\sreach[G,\sigma,x]}\ge m+1\ge h+5$.
In this case, we take $z\coloneqq x$.
So, we may assume that for every $x\in V(G)$ and every set $W\subseteq N^+_G(x)$ of size $m$,
\[\min_{y\in W}\t(y)<\t(x).\]

For each internal node $u$ of $T$ and each $\alpha\in \{0,1\}$, let $d_\alpha(u)$ be the first gate in $\G_\alpha(u)$ to be eliminated.
Let $\tau(u)\coloneqq \max\{\t(d_0(u)),\t(d_1(u))\}$.
Starting at $u_0=r$, we choose a path $P=u_0u_1\ldots u_h$ in $T$ with the following properties:
For each edge $uv\in E(P)$, where $v$ is a child of $u$ with index $(\alpha,i)$, we require
\begin{enumerate}[label=$(\arabic*)$]
    \item $\t(d_\alpha(u))=\tau(u)$, and
    \item $g^{1-\alpha}_{u,i}=d_{1-\alpha}(u)$.
\end{enumerate}
For each $j$ with $0\le j<h$, if $u_j$ is already chosen, then condition $(1)$ uniquely determines $\alpha$, and then condition $(2)$ uniquely determines $i$.
Thus, the two conditions uniquely determine the next node $u_{j+1}$ of $P$ in $T$, which is the child of $u_j$ with index $(\alpha,i)$.
The last node $u_h$ has depth $h$, that is, $u_h$ is a leaf of $T$.
Let $\ell\coloneqq u_h$.

We consider an edge $uv$ of $P$, where $v$ is the child of $u$ with index $(\alpha,i)$.
By condition $(1)$ and the definition of $d_\alpha(u)$, we have
\[\tau(u)=\t(d_\alpha(u))=\min_{g\in \G_\alpha(u)}\t(g).\]
If $v$ is an internal node of $T$, then $d_\alpha(v)$ sends an edge to every gate in $\G_\alpha(u)$ by~\cref{tab:out-neighborhoods}.
Since $\abs{\G_\alpha(u)}=m$, the assumption with $x=d_\alpha(v)$ and $W=\G_\alpha(u)$ gives
\[\tau(u)<\t(d_\alpha(v))\le \tau(v).\]
If $v=\ell$, then each vertex $y\in \Leaf_\ell$ sends an edge to every gate in $\G_\alpha(u)$ by~\cref{tab:out-neighborhoods}.
Applying the same assumption with $x=y$ gives $\tau(u)<\t(y)$ for every $y\in \Leaf_\ell$.

Let $z$ be the first vertex $y\in \Leaf_\ell$ to be eliminated.
We show that $\abs{\sreach[G,\sigma,z]}\ge h+5$.
For each $j$ with $0\le j<h-1$, the node $u_{j+1}$ is internal.
So, $\tau(u_j)<\tau(u_{j+1})$.
For the last edge $u_{h-1}\ell$, we have $\tau(u_{h-1})<\t(z)$, since $z\in \Leaf_\ell$.
Hence, for every $j$ with $0\le j<h$ and every $\gamma\in\{0,1\}$, we have
\[\t(d_\gamma(u_j))\le\tau(u_j)\le\tau(u_{h-1})<\t(z).\]
Thus, both gates $d_0(u_j)$ and $d_1(u_j)$ are eliminated before $z$ at every internal node $u_j$ on $P$.

Let $x$ be one of the apices $a_{u_1},\ldots, a_{u_h}$ or a vertex of $\A$.
By the construction of $G$, the vertex $x$ sends an edge to every vertex of $\Leaf_\ell$.
Since $\abs{\Leaf_\ell}=m$, the assumption with $W=\Leaf_\ell$ and the choice of $z$ give
\[\t(z)=\min_{y\in \Leaf_\ell}\t(y)<\t(x).\]
Hence all $h$ apices and all four vertices of $\A$ are live immediately before $z$ is eliminated.

\begin{claim}\label{cl:sreach}
We have $\{a_{u_j}:1\le j\le h\}\cup\A\subseteq \sreach[G,\sigma,z]$.
\end{claim}
\begin{clproof}
For each $\gamma\in\{0,1\}$, we consider the sequence $Q_\gamma=\left(z,d_\gamma(u_{h-1}),\ldots,d_\gamma(u_0)\right)$.
For $h=3$, \cref{fig:clsearch} illustrates the two paths $Q_0$ and $Q_1$ and shows how $z$ reaches each apex on $P$ and each vertex of $\A$.

We first show that $Q_0$ and $Q_1$ are directed paths from $z$ to $d_0(r)$ and $d_1(r)$ in $G$, respectively.
Let $uv\in E(P)$, where $v$ is the child of $u$ with index $(\alpha,i)$, and let $\beta\coloneqq 1-\alpha$.
By condition $(2)$, we have $g^\beta_{u,i}=d_\beta(u)$.

If $v=\ell$, then by~\cref{tab:out-neighborhoods}, we have
\[N^+_G(z)=\G_\alpha(u)\cup\{d_\beta(u),a_\ell\}.\]
Thus, $z$ sends an edge to each of $d_0(u)$, $d_1(u)$, and $a_\ell$.
If $v\neq \ell$, then $v$ is an internal node of $T$ and we have
\[N^+_G(d_\alpha(v))=\G_\alpha(u)\qquad\text{and}\qquad N^+_G(d_\beta(v))=\{d_\beta(u),a_v\}.\]
Hence $(d_\gamma(v),d_\gamma(u))\in E(G)$ for each $\gamma\in \{0,1\}$.
This implies that for each $\gamma\in \{0,1\}$, $Q_\gamma$ is a directed path from $z$ to $d_\gamma(r)$ in $G$.

For each $\gamma\in \{0,1\}$ and each $p\in \A_\gamma$, the root gate $d_\gamma(r)$ sends an edge to $p$.
So, $Q_\gamma p$ is a directed path from $z$ to $p$ in $G$.
Since $a_\ell\in N^+_G(z)$, the edge $(z,a_\ell)$ gives a directed path from $z$ to $a_\ell$ with no internal vertices.
For each $j$ with $1\le j<h$, the out-neighborhoods above give a unique color $\gamma_j\in \{0,1\}$ with $(d_{\gamma_j}(u_j),a_{u_j})\in E(G)$.
Following $Q_{\gamma_j}$ from $z$ to $d_{\gamma_j}(u_j)$ and then taking the edge $(d_{\gamma_j}(u_j),a_{u_j})$ gives a directed path from $z$ to $a_{u_j}$ in $G$.

Every internal vertex of the constructed paths is a gate $d_\gamma(u_j)$ with $\t(d_\gamma(u_j))<\t(z)$.
Each of the $h$ apices and each vertex of $\A$ is the last vertex of one of the paths and is live immediately before $z$ is eliminated.
Hence, we have 
\[\{a_{u_j}:1\le j\le h\}\cup\A\subseteq \sreach[G,\sigma,z].\]
This proves the claim.
\end{clproof}
The $h$ apices and the four vertices of $\A$ are pairwise distinct.
By~\cref{cl:sreach}, including $z$ itself, we have 
\[\abs{\sreach[G,\sigma,z]}\ge 1+h+4=h+5.\]
This proves the lemma.
\end{proof}

\input{figures/clsearch}

Now, we can show our main theorem combining the results in~\cref{sec:dagw} and~\cref{sec:kw}.

\begin{proof}[Proof of~\cref{thm:main}]
Let $h\ge 1$ and $m\ge h+4$ be integers.
By~\cref{obs:propGhm}(2), the digraph $G_{h,m}$ is strongly connected.
By~\cref{lem:mainDAGw_Ubound} and~\cref{lem:mainDAGw_Lbound}, we have $\dagw(G_{h,m})=5$.
\Cref{lem:mainKw_Ubound} gives $\kw(G_{h,m})\le h+5$.
By~\cref{lem:mainKw_Lbound} and~\cref{thm:kwscol}, we have $\kw(G_{h,m})=\scol(G_{h,m})\ge h+5$.
Thus, we have $\kw(G_{h,m})=h+5$.
This proves the theorem.
\end{proof}

\section{Conclusion}\label{sec:concl}

We proved that for every integer $h\ge 1$, there is a strongly connected digraph of DAG-width $5$ and Kelly-width $h+5$.
Thus, Kelly-width is unbounded on the class of digraphs of DAG-width exactly~$5$.

In our convention, a nonempty acyclic digraph has DAG-width $1$.
For $k\in\{1,2\}$, a nonempty digraph has DAG-width $k$ if and only if it has Kelly-width $k$~\cite[Lemma~10, items~2 and~3]{GH2014}.
This leaves two possible values below five at which Kelly-width could be unbounded.

\begin{question}
For which values of $k\in \{3,4\}$ is Kelly-width unbounded on the class of digraphs of DAG-width exactly $k$?
\end{question}

Amiri et al.~\cite[Theorem~4.4]{AKKRS2015} proved that DAG-width is bounded by a quadratic function of Kelly-width.
In the other direction, Kelly-width is bounded by a function of DAG-width on semi-complete digraphs~\cite{GKRW2021} and on extended directed co-graphs~\cite{GKR2021,Rehs2022}.
The latter class includes all twin-distance-hereditary digraphs~\cite{KR2023}.
We conclude with the following question.

\begin{question}
For which classes $\mathcal{C}$ of digraphs is there a function $f$ such that $\kw(G)\le f(\dagw(G))$ for every digraph $G\in\mathcal{C}$?
\end{question}

\paragraph*{Acknowledgements.}
The authors thank OpenAI for providing a research workspace through its ChatGPT for Academic Researchers program and O-joung Kwon for inviting them to join the workspace.

\paragraph*{AI disclosure.}
We used OpenAI Codex (GPT-6.2 Astra) to explore candidate constructions, develop proof ideas, prepare figures, and revise the exposition.
All mathematical arguments and proofs were independently verified in full by the authors, who also reorganized and edited the presentation for clarity and readability.
The authors take responsibility for the mathematical content of the paper.

\bibliographystyle{plain}
\bibliography{width}

\end{document}

%% file: figures/G21ex.tex
\usetikzlibrary{arrows.meta}%
\begingroup%
\definecolor{gtBlue}{HTML}{2345AF}%
\definecolor{gtRed}{HTML}{BD303B}%
\definecolor{gtGreen}{HTML}{146049}%
\definecolor{gtInk}{HTML}{232C33}%
\definecolor{gtRegion}{gray}{.55}%
\definecolor{gtTree}{gray}{.70}%
\begin{tikzpicture}[
    x=1.22cm,y=1cm,font=\small,text=gtInk,
    region/.style={circle,draw=gtRegion,line width=1.06pt,fill=white,inner sep=0pt},
    vertex/.style={circle,draw=#1,text=#1,fill=white,line width=1.25pt,
      inner sep=.85pt,outer sep=.65pt,minimum size=8.7mm},
    arc/.style={-{Stealth[length=2.25mm,width=1.65mm]},
      shorten <=.35pt,shorten >=.65pt,line width=1.24pt},
    pair/.style={{Stealth[length=1.76mm,width=1.30mm]}-{Stealth[length=1.76mm,width=1.30mm]},
      shorten <=.45pt,shorten >=.45pt,line width=1.05pt},
    cross/.style={preaction={draw=white,line width=3.9pt,arrows=-}},
    treename/.style={font=\normalsize,inner sep=1.25pt,fill=white}]

\coordinate (R) at (0,1.65);
\foreach \b/\X in {0/-3.13,1/3.13}{
  \coordinate (U\b) at (\X,-1.82);
  \foreach \c/\offset in {0/-1.63,1/1.63}{
    \coordinate (W\b\c) at ({\X+\offset},-5.59);
    \draw[gtTree,line width=1.00pt] (U\b)--(W\b\c);
  }
  \draw[gtTree,line width=1.00pt] (R)--(U\b);
}
\node[region,minimum size=2.90cm] at (R) {};
\foreach \b in {0,1}{
  \node[region,minimum size=3.36cm] at (U\b) {};
  \foreach \c in {0,1}
    \node[region,minimum size=2.67cm] (leafcircle\b\c) at (W\b\c) {};
}

\begin{scope}[xshift=-3mm,yshift=5.5mm]
  \draw[rounded corners=4pt,gtGreen,line width=1.22pt] (-6.78,.06) rectangle (-3.36,3.41);
  \foreach \b/\X/\col in {0/-5.90/gtBlue,1/-4.24/gtRed}{
    \draw[rounded corners=2.5pt,draw=\col!58,line width=.86pt]
      ({\X-.70},.21) rectangle ({\X+.70},3.15);
    \coordinate (pairtop\b) at (\X,3.15);
    \node[text=\col] at (\X,2.89) {$\mathsf A_{\b}$};
    \node[vertex=gtGreen] (p\b) at (\X,2.17) {$p_{\b}$};
    \node[vertex=gtGreen] (q\b) at (\X,.72) {$q_{\b}$};
  }
  \node[treename,text=gtGreen] at (-6.36,3.41) {$\mathsf A$};
  \foreach \first/\second in {p0/q0,p1/q1,p0/p1,q0/q1,p0/q1,q0/p1}
     \draw[pair,gtGreen,cross] (\first)--(\second);

  \begin{scope}[shift={(-3.80,.06)},rotate=-34]
    \draw[gtGreen,line width=1.05pt,line join=round,fill=white]
      (0,.043)--(.51,.043)--(.48,.125)--(.75,0)--
      (.48,-.125)--(.51,-.043)--(0,-.043)--cycle;
    \coordinate (tree-set-tip) at (.75,0);
  \end{scope}
  \node[text=gtGreen,anchor=west,inner sep=1.5pt] at (tree-set-tip) {$V_r$};
\end{scope}

\foreach \c/\off/\col in {0/-.62/gtBlue,1/.62/gtRed}
  \node[vertex=\col] (r\c) at (\off,1.64) {$g_r^{\c}$};
\foreach \b/\X in {0/-3.13,1/3.13}{
  \node[vertex=gtInk] (a\b) at (\X,-1.21) {$a_{u_\b}$};
  \foreach \c/\off/\col in {0/-.77/gtBlue,1/.77/gtRed}
    \node[vertex=\col] (g\b\c) at ({\X+\off},-2.34) {$g^{\c}_{u_\b}$};
  \foreach \c/\offset in {0/-1.63,1/1.63}{
    \node[vertex=gtInk] (z\b\c) at ({\X+\offset},-4.89) {$z_{\ell_{\b\c}}$};
    \node[vertex=gtInk] (a\b\c) at ({\X+\offset},-6.29) {$a_{\ell_{\b\c}}$};
    \draw[pair,gtInk] (z\b\c)--(a\b\c);
  }
}

\foreach \b in {0,1}{
  \draw[arc,gtInk,cross] (a\b.west) .. controls +(-1.86,0) and +(-.18,1.44) .. (leafcircle\b0.134);
  \draw[arc,gtInk,cross] (a\b.east) .. controls +( 1.86,0) and +( .18,1.44) .. (leafcircle\b1.46);
}

\draw[arc,gtBlue,cross] (r0) .. controls +(-1.04,1.16) and +(1.18,0) .. (-4.78,4.17)
                             .. controls +(-.70,0) and +(.44,.35) .. (pairtop0);
\draw[arc,gtRed,cross]  (r1) .. controls +(-.54,1.31) and +(1.08,0) .. (-2.26,4.52)
                             .. controls +(-.88,0) and +(.48,.44) .. (pairtop1);

\draw[arc,gtBlue,cross] (g00) .. controls +(-.30,1.42) and +(-1.45,-.64) .. (r0);
\draw[arc,gtRed,cross]  (g01) .. controls +(.51,1.43) and +(-.79,-1.20) .. (r1);
\draw[arc,gtBlue,cross] (g10) .. controls +(-.51,1.43) and +(.79,-1.20) .. (r0);
\draw[arc,gtRed,cross]  (g11) .. controls +(.30,1.42) and +(1.45,-.64) .. (r1);

\foreach \b in {0,1}{
  \draw[arc,gtInk] (a\b) to[bend right=12] (g\b0);
  \draw[arc,gtInk] (a\b) to[bend left=12] (g\b1);
}
\draw[arc,gtRed]  (g01) to[bend left=18] (a0);
\draw[arc,gtBlue] (g10) to[bend right=18] (a1);

\foreach \b in {0,1}{
  \draw[arc,gtBlue,cross] (z\b0) .. controls +(100:.88) and +(-133:.86) .. (g\b0);
  \draw[arc,gtRed,cross]  (z\b0) .. controls +(45:1.00) and +(-131:.75) .. (g\b1);
  \draw[arc,gtBlue,cross] (z\b1) .. controls +(135:1.00) and +(-49:.75) .. (g\b0);
  \draw[arc,gtRed,cross]  (z\b1) .. controls +(80:.88) and +(-47:.86) .. (g\b1);
}

\node[treename] at (1.39,1.82) {$r$};
\foreach \b/\sign in {0/-1,1/1}{
  \node[treename] at ([shift={({1.74*\sign},.87)}]U\b) {$u_\b$};
  \foreach \c in {0,1}
    \node[treename] at ([yshift=-1.62cm]W\b\c) {$\ell_{\b\c}$};
}
\end{tikzpicture}%
\endgroup%

%% file: figures/out-nbrs.tex
\begin{table}[!t]
    \centering
    \renewcommand{\arraystretch}{1.3}
    \begin{tabular}{@{}l@{\qquad}l@{\qquad}l@{}}
    \hline
    Type & Vertex $x$ & $N^+_{G_{h,m}}(x)$ \\
    \hline
    Clique vertex & $x\in\mathsf{A}$ & $V(G_{h,m})\setminus\{x\}$ \\
    Gate at the root & $g^\beta_{r,j}$ & $\A_\beta$ \\
    Gate at an internal node $v\ne r$
      & $g^\alpha_{v,j}$ & $\mathsf{G}_\alpha(u)$ \\
      & $g^{1-\alpha}_{v,j}$ & $\{g^{1-\alpha}_{u,i},a_v\}$ \\
    Leaf vertex at $v$ & $z_{v,j}$
      & $\mathsf{G}_\alpha(u)\cup\{g^{1-\alpha}_{u,i},a_v\}$ \\
    Apex at a non-root node $v$ & $a_v$ & $V_v\setminus\{a_v\}$ \\
    \hline
    \end{tabular}
    \caption[Out-neighborhoods in $G_{h,m}$]{Out-neighborhoods in $G_{h,m}$.
    For each non-root node $v$, let $u$ be its parent and let $(\alpha,i)$ be its index at $u$. Here, $j\in[m]$ and $\beta\in\{0,1\}$.}
    \label{tab:out-neighborhoods}
\end{table}

%% file: figures/clcase3.tex
\begin{figure}[tbp]
\centering
\begingroup
\definecolor{chBlue}{HTML}{2345AF}
\definecolor{chRed}{HTML}{BD303B}
\definecolor{chInk}{HTML}{232C33}
\definecolor{chGreen}{HTML}{146049}
\definecolor{chCop}{HTML}{25804E}
\definecolor{chRobber}{HTML}{955700}
\begin{tikzpicture}[
    x=1cm, y=1cm, text=chInk,
    vertex/.style={circle, draw=#1, text=#1, fill=white, line width=.85pt,
        minimum size=5.2mm, inner sep=0pt, outer sep=.45pt,
        font=\fontsize{8.5}{9.5}\selectfont},
    tree node/.style={circle, draw=black!45, fill=white,
        line width=.75pt, minimum size=16.8mm, inner sep=0pt, outer sep=0pt},
    tree edge/.style={draw=black!30, line width=.7pt},
    exit arc/.style={->, >=stealth, line width=.9pt,
        preaction={draw=white, line width=2.5pt,-}},
    cop/.style={draw=chCop, line width=1.45pt},
    robber/.style={diamond, aspect=1, draw=chRobber, fill=yellow!30!white,
        minimum size=7.9mm, inner sep=0pt, line width=.85pt},
    small label/.style={font=\small, inner sep=1pt}
]
\newcommand{\CopRing}[1]{\draw[cop] (#1.center) circle[radius=3.35mm];}
\newcommand{\TreeGroup}[4]{%
    \node[tree node] (#1) at (#2,#3) {};
    \node[small label,anchor=west] at ([xshift=1.5pt]#1.east) {$#4$};
}
\newcommand{\LocalVertices}[4]{%
    \node[vertex=chInk] (#1a) at ([yshift=4.0mm]#1.center) {$a_{#2}$};
    \node[vertex=chBlue] (#1b) at ([xshift=-3.6mm,yshift=-2.5mm]#1.center) {$#3$};
    \node[vertex=chRed] (#1r) at ([xshift=3.6mm,yshift=-2.5mm]#1.center) {$#4$};
}
\foreach \stage/\offset in {0/0,1/5.32,2/10.64}{
  \begin{scope}[xshift=\offset cm]
    \ifcase\stage
      \node at (2.29,1.58) {\textbf{(a)}\enspace Initial position};
      \node[font=\small] at (2.29,1.12) {$\B(u)$};
    \or
      \node at (2.29,1.58) {\textbf{(b)}\enspace Occupy $g$};
      \node[font=\small] at (2.29,1.12) {$\B(u)\cup\{g\}$};
    \or
      \node at (2.29,1.58) {\textbf{(c)}\enspace Occupy $a_w$};
      \node[font=\small] at (2.29,1.12) {$\B(w)$};
    \fi
    \draw[chGreen, rounded corners=2pt, line width=.8pt]
      (.10,-1.22) rectangle (1.99,.78);
    \node[small label,text=chGreen,fill=white] at (1.05,.78) {$\A$};
    \foreach \k/\xx/\tone in {0/.61/chBlue,1/1.48/chRed}{
      \draw[\tone!60, rounded corners=1.4pt, line width=.5pt]
        (\xx-.39,-1.12) rectangle (\xx+.39,.57);
      \node[font=\scriptsize,text=\tone,fill=white,inner sep=.6pt]
        at (\xx,.57) {$\A_{\k}$};
      \node[vertex=chGreen] (p\k) at (\xx,.04) {$p_{\k}$};
      \node[vertex=chGreen] (q\k) at (\xx,-.72) {$q_{\k}$};
    }
    \CopRing{p0}\CopRing{q0}
    \draw[draw=black!48, dashed, rounded corners=6pt, line width=.55pt]
      (.69,-6.63) rectangle (4.25,-2.90);
    \node[small label,fill=white] at (3.89,-2.90) {$V_w$};
    \draw[tree edge] (3.59,0) -- (2.85,-1.82) -- (2.87,-3.92) -- (1.73,-5.62);
    \TreeGroup{v}{3.59}{0}{v}
    \TreeGroup{u}{2.85}{-1.82}{u}
    \TreeGroup{w}{2.87}{-3.92}{w}
    \TreeGroup{t}{1.73}{-5.62}{t}
    \LocalVertices{v}{v}{g^0}{g^1}
    \LocalVertices{u}{u}{g^0}{g}
    \LocalVertices{w}{w}{g^0}{g^1}
    \node[robber] at ([xshift=-3.6mm,yshift=-2.5mm]t.center) {};
    \LocalVertices{t}{t}{x}{g^1}
    \draw[exit arc,chBlue] (wb) to[out=140,in=-110] (ub);
    \ifnum\stage=0
      \draw[exit arc,chRed] (wr) to[out=40,in=-70] (ur);
    \else
      \draw[exit arc,chRed,shorten >=2.1pt] (wr) to[out=40,in=-70] (ur);
      \CopRing{ur}
    \fi
    \ifnum\stage<2
      \CopRing{vr}\CopRing{ua}
    \else
      \CopRing{wa}
    \fi
  \end{scope}
}
\node[vertex=chInk] (keyCop) at (5.47,-7.17) {};
\CopRing{keyCop}
\node[small label,anchor=west] at (5.93,-7.17) {cop};
\node[robber] at (8.19,-7.17) {};
\node[vertex=chBlue] at (8.19,-7.17) {$x$};
\node[small label,anchor=west] at (8.65,-7.17) {robber};
\end{tikzpicture}
\endgroup
\caption{The two moves from $\B(u)$ to $\B(w)$, when the robber stays at $x$.
Only one branch is shown. Here $m=1$, each child on the path from the root
to $w$ has index $(0,1)$, and $g=g^1_{u,1}$. The cops on $\B_0(u)=\A_0$ stay throughout.
In (b), the fifth cop occupies $g$. In (c), the cops release
$\B_1(u)=\{g^1_{v,1},a_u\}$ and keep $g$ occupied while placing a cop on $a_w$.
The arrows show the two exits from $V_w$. Only the blue exit is open during
the second move. A robber who leaves $V_w$ on either move is caught by the upward chase.}
\label{fig:case3}
\end{figure}
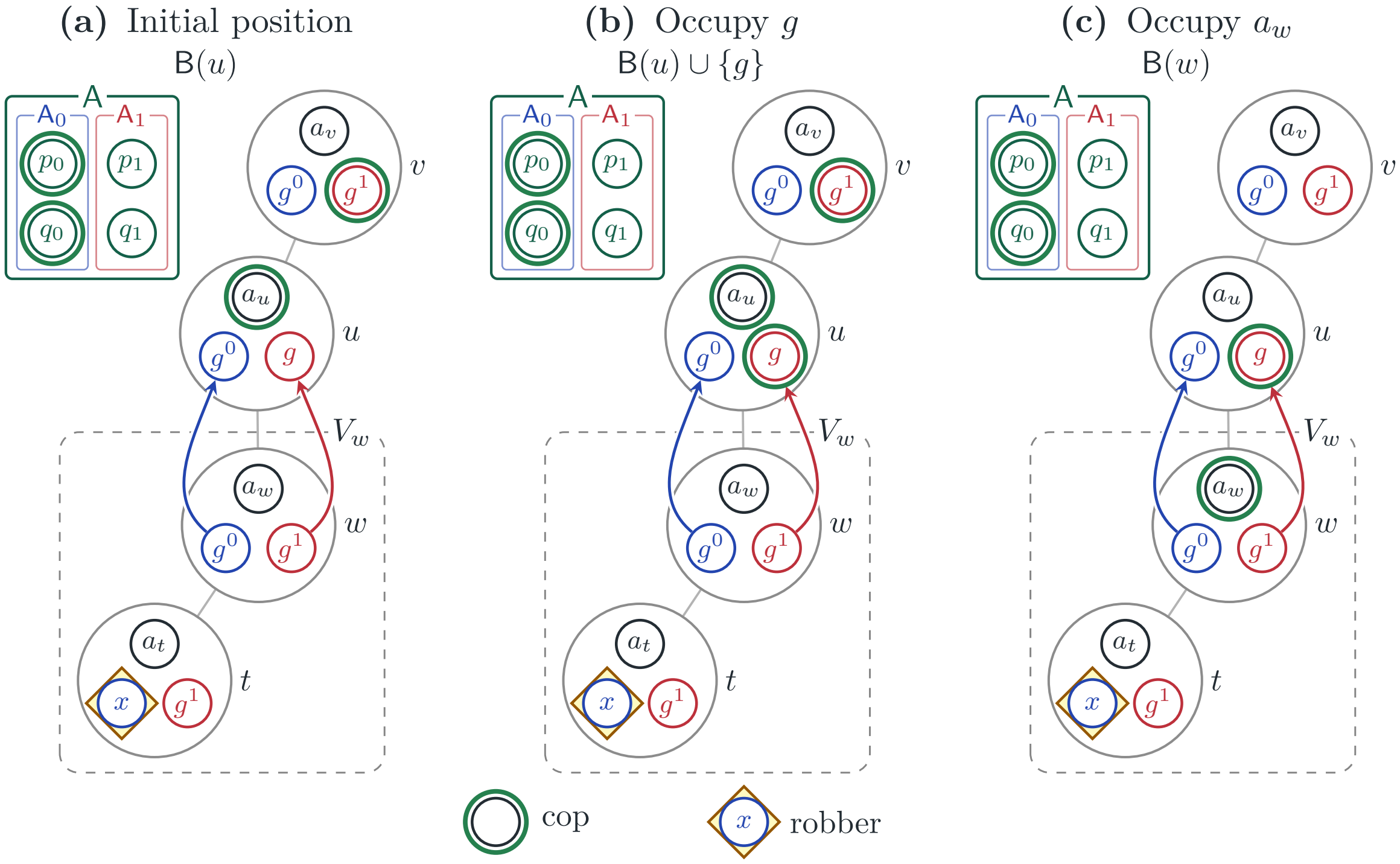

%% file: figures/clsearch.tex
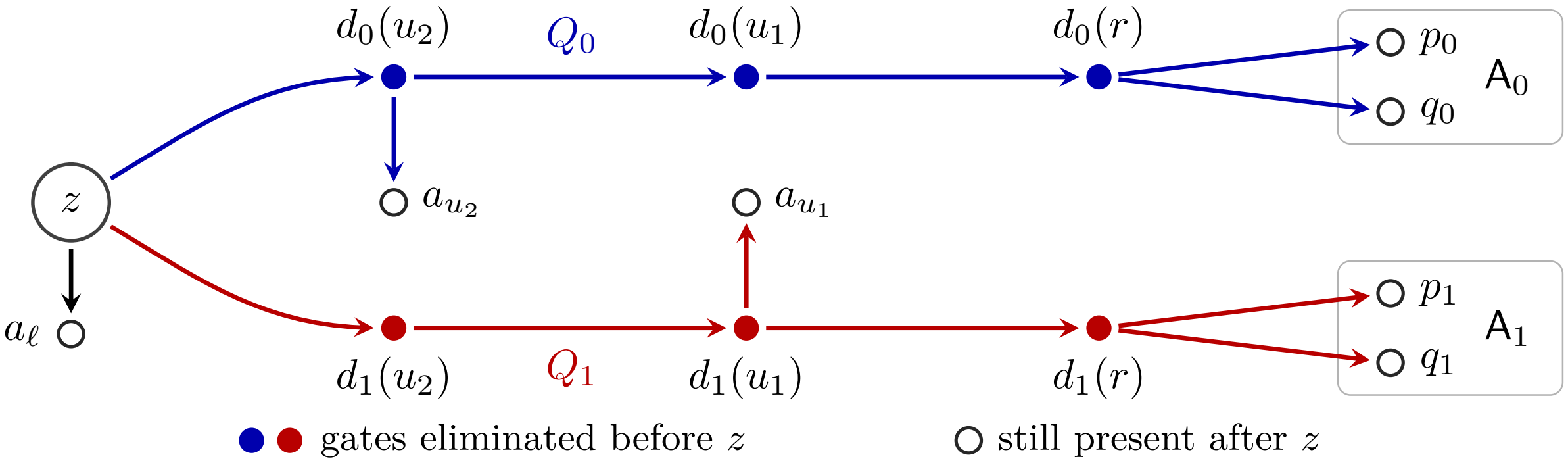
\begin{figure}[t]
    \centering
    \resizebox{0.96\linewidth}{!}{%
    \begin{tikzpicture}[
        x=1cm,y=1cm,>=stealth,
        every node/.style={font=\small},
        zero/.style={draw=blue!68!black},
        one/.style={draw=red!72!black},
        gate/.style={circle,inner sep=0pt,minimum size=6pt},
        live/.style={circle,draw=black!85,fill=white,line width=.8pt,
                     inner sep=0pt,minimum size=6pt},
        arc/.style={->,line width=1.05pt,shorten <=1.5pt,shorten >=1.5pt}
    ]
        \node[draw=black!75,circle,line width=.85pt,minimum size=6.4mm,
              inner sep=0pt] (z) at (.30,0) {$z$};
        \node[live] (al) at (.30,-1.10) {};
        \node[anchor=east] at (.19,-1.10) {$a_\ell$};
        \draw[arc] (z) -- (al);

        \foreach \name/\xx/\tree in {u/3.00/{u_2},v/5.95/{u_1},r/8.90/{r}} {
            \node[gate,fill=blue!68!black] (t\name) at (\xx,1.05) {};
            \node[gate,fill=red!72!black]  (b\name) at (\xx,-1.05) {};
            \node[above=3pt] at (t\name) {$d_0(\tree)$};
            \node[below=3pt] at (b\name) {$d_1(\tree)$};
        }
        \draw[arc,zero] (z) to[out=31,in=180] (tu);
        \draw[arc,one]  (z) to[out=-31,in=180] (bu);
        \foreach \src/\dst in {u/v,v/r} {
            \draw[arc,zero] (t\src) -- (t\dst);
            \draw[arc,one]  (b\src) -- (b\dst);
        }
        \node[above,text=blue!68!black] at (4.49,1.10) {$Q_0$};
        \node[below,text=red!72!black]  at (4.49,-1.10) {$Q_1$};

        \node[live] (au) at (3.00,0) {};
        \node[live] (av) at (5.95,0) {};
        \node[anchor=west] at (3.10,0) {$a_{u_2}$};
        \node[anchor=west] at (6.05,0) {$a_{u_1}$};
        \draw[arc,zero] (tu) -- (au);
        \draw[arc,one]  (bv) -- (av);

        \foreach \idx/\style/\source/\yy in {0/zero/tr/1.05,1/one/br/-1.05} {
            \begin{scope}[yshift=\yy cm]
                \draw[black!30,rounded corners=3pt] (10.9,-.56) rectangle (12.78,.56);
                \node[live] (p\idx) at (11.34,.29) {};
                \node[live] (q\idx) at (11.34,-.29) {};
                \node[anchor=west] at (11.45,.29) {$p_{\idx}$};
                \node[anchor=west] at (11.45,-.29) {$q_{\idx}$};
                \node at (12.32,0) {$\mathsf A_{\idx}$};
            \end{scope}
            \draw[arc,\style] (\source) -- (p\idx);
            \draw[arc,\style] (\source) -- (q\idx);
        }
        \node[gate,fill=blue!68!black] at (1.81,-1.99) {};
        \node[gate,fill=red!72!black]  at (2.13,-1.99) {};
        \node[anchor=west,font=\footnotesize] at (2.25,-1.99) {gates eliminated before $z$};
        \node[live] at (7.81,-1.99) {};
        \node[anchor=west,font=\footnotesize] at (7.92,-1.99) {still present after $z$};
    \end{tikzpicture}}
    \caption{The paths $Q_0$ and $Q_1$ for a chosen path $P=ru_1u_2\ell$
    when $h=3$ and $m\ge 7$. The first coordinates of the indices of $u_1$
    and $u_2$ at their parents are $0$ and $1$, respectively.
    The vertex $z$ can reach the three apices and the four vertices of
    $\mathsf A$ by directed paths whose internal vertices were eliminated before $z$.}
    \label{fig:clsearch}
\end{figure}

%% file: width.bib
@article {KR2023,
    AUTHOR = {Komander, Dominique and Rehs, Carolin},
     TITLE = {Twin-distance-hereditary digraphs},
   JOURNAL = {Theoret. Comput. Sci.},
  FJOURNAL = {Theoretical Computer Science},
    VOLUME = {968},
      YEAR = {2023},
     PAGES = {Paper No. 114009, 12},
      ISSN = {0304-3975,1879-2294},
   MRCLASS = {05C75 (05C12 05C20 68R10)},
  MRNUMBER = {4604865},
MRREVIEWER = {Hsin-Hao\ Lai},
       DOI = {10.1016/j.tcs.2023.114009},
       URL = {https://doi.org/10.1016/j.tcs.2023.114009},
}

@phdthesis{Rehs2022,
    AUTHOR = {Rehs, Carolin},
     TITLE = {Comparing and computing parameters for directed graphs},
    SCHOOL = {Heinrich-Heine-Universit{\"a}t D{\"u}sseldorf},
      YEAR = {2022},
       URL = {https://docserv.uni-duesseldorf.de/servlets/DocumentServlet?id=59254},
}

@article {GKR2021,
    AUTHOR = {Gurski, Frank and Komander, Dominique and Rehs, Carolin},
     TITLE = {How to compute digraph width measures on directed co-graphs},
   JOURNAL = {Theoret. Comput. Sci.},
  FJOURNAL = {Theoretical Computer Science},
    VOLUME = {855},
      YEAR = {2021},
     PAGES = {161--185},
      ISSN = {0304-3975,1879-2294},
   MRCLASS = {68R10},
  MRNUMBER = {4198340},
       DOI = {10.1016/j.tcs.2020.11.047},
       URL = {https://doi.org/10.1016/j.tcs.2020.11.047},
}

@incollection {GKRW2021,
    AUTHOR = {Gurski, Frank and Komander, Dominique and Rehs, Carolin and
              Wiederrecht, Sebastian},
     TITLE = {Directed width parameters on semicomplete digraphs},
 BOOKTITLE = {Combinatorial optimization and applications},
    SERIES = {Lecture Notes in Comput. Sci.},
    VOLUME = {13135},
     PAGES = {615--628},
 PUBLISHER = {Springer, Cham},
      YEAR = {[2021] \copyright 2021},
      ISBN = {978-3-030-92680-9; 978-3-030-92681-6},
   MRCLASS = {68Q19 (05C85)},
  MRNUMBER = {4394579},
       DOI = {10.1007/978-3-030-92681-6\_48},
       URL = {https://doi.org/10.1007/978-3-030-92681-6_48},
}

@techreport{GH2014,
    AUTHOR = {Gruber, Hermann and Holzer, Markus},
     TITLE = {Regular expressions from deterministic finite automata, revisited},
INSTITUTION = {Institut f{\"u}r Informatik,
               Justus-Liebig-Universit{\"a}t Gie{\ss}en},
      TYPE = {IFIG Research Report},
    NUMBER = {1403},
      YEAR = {2014},
       URL = {https://www.informatik.uni-giessen.de/reports/Report1403.pdf},
}

@phdthesis{O2017,
  author  = {Obdr{\v{z}}{\'a}lek, Jan},
  title   = {Graphs, Their Width, and Logic},
  school  = {Masaryk University, Faculty of Informatics},
  address = {Brno, Czech Republic},
  year    = {2017},
  type    = {Habilitation thesis},
  url     = {https://muni.cz}
}

@incollection {AKKRS2015,
    AUTHOR = {Amiri, Saeed Akhoondian and Kaiser, {\L}ukasz and Kreutzer,
              Stephan and Rabinovich, Roman and Siebertz, Sebastian},
     TITLE = {Graph searching games and width measures for directed graphs},
 BOOKTITLE = {32nd {I}nternational {S}ymposium on {T}heoretical {A}spects of
              {C}omputer {S}cience},
    SERIES = {LIPIcs. Leibniz Int. Proc. Inform.},
    VOLUME = {30},
     PAGES = {34--47},
 PUBLISHER = {Schloss Dagstuhl. Leibniz-Zent. Inform., Wadern},
      YEAR = {2015},
      ISBN = {978-3-939897-78-1},
   MRCLASS = {68R10 (05C57 91A24 91A43)},
  MRNUMBER = {3356401},
}

@article {JRST2001,
    AUTHOR = {Johnson, Thor and Robertson, Neil and Seymour, Paul D. and
              Thomas, Robin},
     TITLE = {Directed tree-width},
   JOURNAL = {J. Combin. Theory Ser. B},
  FJOURNAL = {Journal of Combinatorial Theory. Series B},
    VOLUME = {82},
      YEAR = {2001},
    NUMBER = {1},
     PAGES = {138--154},
      ISSN = {0095-8956,1096-0902},
   MRCLASS = {05C20 (05C83 05C85)},
  MRNUMBER = {1828440},
MRREVIEWER = {V\'aclav\ Koubek},
       DOI = {10.1006/jctb.2000.2031},
       URL = {https://doi.org/10.1006/jctb.2000.2031},
}

@article {ST1993,
    AUTHOR = {Seymour, Paul D. and Thomas, Robin},
     TITLE = {Graph searching and a min-max theorem for tree-width},
   JOURNAL = {J. Combin. Theory Ser. B},
  FJOURNAL = {Journal of Combinatorial Theory. Series B},
    VOLUME = {58},
      YEAR = {1993},
    NUMBER = {1},
     PAGES = {22--33},
      ISSN = {0095-8956,1096-0902},
   MRCLASS = {05C99 (05C05)},
  MRNUMBER = {1214888},
       DOI = {10.1006/jctb.1993.1027},
       URL = {https://doi.org/10.1006/jctb.1993.1027},
}

@article {RS1986GM2,
    AUTHOR = {Robertson, Neil and Seymour, Paul D.},
     TITLE = {Graph minors. {II}. {A}lgorithmic aspects of tree-width},
   JOURNAL = {J. Algorithms},
  FJOURNAL = {Journal of Algorithms},
    VOLUME = {7},
      YEAR = {1986},
    NUMBER = {3},
     PAGES = {309--322},
      ISSN = {0196-6774},
   MRCLASS = {05C05 (05C38)},
  MRNUMBER = {855559},
MRREVIEWER = {Paolo\ Toth},
       DOI = {10.1016/0196-6774(86)90023-4},
       URL = {https://doi.org/10.1016/0196-6774(86)90023-4},
}

@techreport{H2007complexity,
  title={Complexity and infinite games on finite graphs},
  author={Hunter, Paul William},
  year={2007},
  institution={University of Cambridge, Computer Laboratory}
}

@article{HKLW2025,
  title={Unavoidable butterfly minors in digraphs of large cycle rank},
  author={Hatzel, Meike and Kwon, O-joung and Lee, Myounghwan and Wiederrecht, Sebastian},
  journal={arXiv preprint arXiv:2507.11814},
  year={2025}
}

@article {HK2008,
    AUTHOR = {Hunter, Paul and Kreutzer, Stephan},
     TITLE = {Digraph measures: {K}elly decompositions, games, and
              orderings},
   JOURNAL = {Theoret. Comput. Sci.},
  FJOURNAL = {Theoretical Computer Science},
    VOLUME = {399},
      YEAR = {2008},
    NUMBER = {3},
     PAGES = {206--219},
      ISSN = {0304-3975,1879-2294},
   MRCLASS = {05C85 (05C78 68R10)},
  MRNUMBER = {2419778},
MRREVIEWER = {Sang-il\ Oum},
       DOI = {10.1016/j.tcs.2008.02.038},
       URL = {https://doi.org/10.1016/j.tcs.2008.02.038},
}

@article {BDHKO2012,
    AUTHOR = {Berwanger, Dietmar and Dawar, Anuj and Hunter, Paul and
              Kreutzer, Stephan and Obdr\v{z}\'alek, Jan},
     TITLE = {The {DAG}-width of directed graphs},
   JOURNAL = {J. Combin. Theory Ser. B},
  FJOURNAL = {Journal of Combinatorial Theory. Series B},
    VOLUME = {102},
      YEAR = {2012},
    NUMBER = {4},
     PAGES = {900--923},
      ISSN = {0095-8956,1096-0902},
   MRCLASS = {68R10 (05C05 05C20 05C57 68Q60)},
  MRNUMBER = {2927413},
MRREVIEWER = {Cheng-Kuan\ Lin},
       DOI = {10.1016/j.jctb.2012.04.004},
       URL = {https://doi.org/10.1016/j.jctb.2012.04.004},
}

@article {MTV2010,
    AUTHOR = {Meister, Daniel and Arne Telle, Jan and Vatshelle, Martin},
     TITLE = {Recognizing digraphs of {K}elly-width 2},
   JOURNAL = {Discrete Appl. Math.},
  FJOURNAL = {Discrete Applied Mathematics. The Journal of Combinatorial
              Algorithms, Informatics and Computational Sciences},
    VOLUME = {158},
      YEAR = {2010},
    NUMBER = {7},
     PAGES = {741--746},
      ISSN = {0166-218X,1872-6771},
   MRCLASS = {05C20 (05C12)},
  MRNUMBER = {2602823},
       DOI = {10.1016/j.dam.2009.09.018},
       URL = {https://doi.org/10.1016/j.dam.2009.09.018},
}
